\documentclass[a4paper, 11pt]{article}
\usepackage[mathscr]{eucal}
\usepackage{amssymb}
\usepackage{latexsym}
\usepackage{amsmath}
\usepackage{amsthm}
\usepackage{psfrag}
\usepackage{a4wide}

\newtheorem{theorem}{Theorem}[section]
\newtheorem{proposition}[theorem]{Proposition}
\newtheorem{lemma}[theorem]{Lemma}
\newtheorem{corollary}[theorem]{Corollary}
\theoremstyle{definition}
\newtheorem{definition}[theorem]{Definition}
\newtheorem*{constructionA}{Construction A}

\newtheorem{remark}[theorem]{Remark}

\newtheorem{example}[theorem]{Example}

\makeatletter
\@addtoreset{equation}{section}

\makeatother
\title{Bivariate linear programming and tight designs in the nonbinary Johnson scheme}
\author{Hiroshi Nozaki\thanks{Department of Mathematics Education, 
	Aichi University of Education, 
	1 Hirosawa, Igaya-cho, 
	Kariya, Aichi 448-8542, 
	Japan. {\tt hnozaki@auecc.aichi-edu.ac.jp}} 
    \and Yuta Watanabe\thanks{Department of Mathematics Education, 
	Aichi University of Education, 
	1 Hirosawa, Igaya-cho, 
	Kariya, Aichi 448-8542, 
	Japan. {\tt ywatanabe@auecc.aichi-edu.ac.jp}}}

\begin{document}

\maketitle

\begin{center}
\textit{Dedicated to Professor Jack Koolen on the occasion of his 60th birthday.}
\end{center}

\renewcommand{\thefootnote}{\fnsymbol{footnote}}
\footnote[0]{2020 Mathematics Subject Classification: 05E30 (05B30)
}

\begin{abstract}
We develop the bivariate linear programming (LP) method for codes
and designs in the nonbinary Johnson scheme $J_q(w,n)$, defined
on the set of words of length $n$ and Hamming weight $w$ over an
alphabet of size $q$.
We show that codes attaining the LP bounds in the Johnson and
Hamming schemes can be combined to obtain codes attaining the
bivariate LP bound.
As an application of the LP method, together with the integrality
of parameters and the zeros of bivariate orthogonal polynomials,
we establish the nonexistence of tight $(r,s)$-designs for even
$r$ and $s$ with $4\leq r\leq w\leq35$ and $2\leq s\leq r$,
provided that $n\geq w+r$ and $q\geq3$.
Furthermore, we investigate the relationship between tight
$(2,2)$-designs and square group divisible designs, and establish
sufficient conditions for the latter to be symmetric.
In the ternary case, we characterize antipodal tight $(2,2)$-designs
in terms of balanced weighing matrices,
give sufficient conditions for antipodality,
and construct an infinite family of non-antipodal tight $(2,2)$-designs.
\end{abstract}

\noindent
\textbf{Keywords:} Nonbinary Johnson scheme, Bivariate $Q$-polynomial property, Linear programming, Tight design, Group divisible design, Balanced weighing matrix

\section{Introduction}

Delsarte's theory of association schemes provides a unified
framework for the study of codes and designs
\cite{D73,D76,D78,BBTZ17}.
In particular, designs in the Johnson and Hamming schemes
correspond to block designs and orthogonal arrays, respectively
\cite{D73,CD2007,BBTZ17}.
Recently, the notions of $P$- and $Q$-polynomial association
schemes have been extended to the multivariate setting
\cite{BCPVZ24,BKZZ25}.
The nonbinary Johnson scheme \cite{TAG85}, which generalizes
both the Johnson and Hamming schemes, has been shown to admit
a bivariate $Q$-polynomial structure \cite{BKZZ24,CVZZ24}.
This structure enables us to extend several classical methods
for codes and designs in $Q$-polynomial association schemes
to the bivariate setting.
In this paper, we develop the bivariate linear programming
method for codes and designs in the nonbinary Johnson scheme
and investigate the existence and structure of tight
$(r,s)$-designs. 

Let $F=\{0,1,\ldots,q-1\}$ and let $W_w(n,q)$ denote the set
of vectors in $F^n$ of Hamming weight $w$.
The nonbinary Johnson scheme $J_q(w,n)$ is defined on $W_w(n,q)$.
In \cite{NWarXiv}, we introduced the notion of $(r,s)$-designs
as a combinatorial characterization of certain $T$-designs
in the nonbinary Johnson scheme.
For integers $0\leq s\leq r\leq w$ and $\lambda\geq1$,
a subset $Y$ of $W_w(n,q)$ is called
an \emph{$(r,s)$-$(n,w,q,\lambda)$-design} if, for any $r$ distinct
coordinates and any prescribed nonzero symbols on $s$ of them,
there are exactly $\lambda$ elements of $Y$ that contain the
$r$ coordinates in their supports and have the prescribed symbols
on the $s$ coordinates.
This notion includes block designs and orthogonal arrays as
special cases (see \cite{CD2007,NWarXiv}).
A simple construction of $(r,s)$-designs is obtained by combining
an $r$-design with an orthogonal array of strength $s$.
We refer to this construction as Construction A.

One of the main tools for studying codes and designs in
association schemes is the linear programming (LP) bound
developed by Delsarte \cite{D73,D78}.
The LP method has also played a central role in the study
of spherical codes and designs \cite{DGS77}. 
The linear programming method in the nonbinary Johnson
scheme was previously studied by Aaltonen \cite{A90},
who derived asymptotic upper bounds on the information
rate of nonbinary codes.
See also Ben-Haim and Litsyn \cite{BL07} for further upper bounds.
In contrast, we focus on the construction of codes
attaining the LP bound and on the application of the
bivariate LP method to the existence and structure
of tight $(r,s)$-designs.
For the nonbinary Johnson scheme, the LP bound can be formulated
in terms of bivariate orthogonal polynomials, which are expressed
as products of Hahn and Krawtchouk polynomials
\cite{TAG85,CVZZ24,BKZZ24}.

We show that codes attaining the LP bounds in the Johnson and
Hamming schemes can be combined to obtain codes attaining the
bivariate LP bound in the nonbinary Johnson scheme.
More precisely, let $\mathcal B\subset J(n,w)$ and
$C\subset H(w,q-1)$ be codes attaining their respective LP bounds.
Put $m=\min\{w,n-w\}$, and let
\[
P(y)=\sum_{a=0}^{m}c_aQ_a^{(n,w)}(y),
\qquad
H(x)=\sum_{b=0}^{w}d_bK_b^{(w,q-1)}(x)
\]
be corresponding LP polynomials, where $c_a,d_b\geq0$.
Then the code $Y\subset J_q(w,n)$ obtained from $\mathcal B$
and $C$ by Construction A attains the bivariate LP bound
with the LP polynomial
\[
F(x,y)=P(y)\sum_{b=0}^{w}d_bK_b^{(w-y,q-1)}(x)
\]
(Theorem~\ref{thm:LP_product}). 
The proof relies on the nonnegativity of the Krein parameters of the nonbinary Johnson scheme. 
This result provides a systematic method for constructing
codes attaining the bivariate LP bound from known optimal codes
in the Johnson and Hamming schemes.
For instance, combining the Witt design $S(4,7,23)$ with the
binary $[7,4,3]$ Hamming code (see \cite{CD2007,MS77})
yields a code of size $4048$ in $J_3(7,23)$ attaining
the bivariate LP bound (Example~\ref{ex:witt-hamming}).

We next investigate the existence of tight $(r,s)$-designs.
The Fisher-type bound established in \cite{NWarXiv} states that
an $(r,s)$-design $Y$ with $r=2e$, $s=2f$, and
$r\leq\min\{w,n-w\}$ satisfies
\[
|Y|\geq
\binom{n}{e}\sum_{j=0}^{f}(q-2)^j\binom{e}{j}.
\]
An $(r,s)$-design attaining this bound is said to be
\emph{tight}.
The existence and classification of tight designs have been
central problems in various design theories
\cite{B77,BD79,EIN79,DSG13,BBTZ17,X26}.
A classical approach to the nonexistence of tight designs
is to investigate the zeros of certain orthogonal polynomials
\cite{D73,D78,B77,BD79}.
As we show in Section~\ref{sec:3}, every distance pair
between distinct elements of a tight $(r,s)$-design
is a zero of a certain bivariate polynomial. 

For fixed even integers $r$ and $s$ with $0\leq s\leq r$
and $r\geq2$, and fixed $w\geq r$, we first establish the
nonexistence of tight $(r,s)$-designs for sufficiently large $n$
(Theorem~\ref{thm:nonexistence_large_n}).
For $s\geq2$, we further reduce the existence problem to
finitely many parameter sets.
By combining the integrality of the parameters, the zeros
of the bivariate polynomial, and the LP bound for codes,
we prove that no tight $(r,s)$-design exists in $J_q(w,n)$
for any $q>2$ and $n\geq w+r$, provided that
$4\leq w\leq35$, $r$ and $s$ are even,
$4\leq r\leq w$, and $2\leq s\leq r$
(Theorem~\ref{thm:nonexistence_small_w}).

In contrast to tight $(r,s)$-designs of higher strength,
there are various examples of tight $(2,2)$-designs.
Group divisible designs and balanced weighing matrices
are classical objects in combinatorial design theory
\cite{CD2007}.
We establish a correspondence between tight $(2,2)$-designs
and square group divisible designs, and give sufficient
conditions for the corresponding group divisible designs
to be symmetric (see \cite{Connor1952,Jungnickel1980} for
related results on square group divisible designs).
In the ternary case, we show that antipodal tight
$(2,2)$-designs are characterized by balanced weighing matrices
(Proposition~\ref{prop:BW}).
Furthermore, we give sufficient conditions for tight ternary
$(2,2)$-designs to be antipodal.
We also construct an infinite family of non-antipodal tight ternary $(2,2)$-designs with parameters
\[
n=\frac{3^d-1}{2},\qquad
w=3^{d-1},\qquad
\lambda=3^{d-2}
\]
for every integer $d\ge 3$
(Theorem~\ref{thm:non-antipodal-family}).
In fact, these designs contain no antipodal pairs.
These results provide a connection between tight designs
in multivariate $Q$-polynomial association schemes and
classical combinatorial structures.

This paper is organized as follows.
In Section 2, we recall the nonbinary Johnson scheme and
the associated bivariate orthogonal polynomials.
In Section 3, we develop the bivariate LP method for codes
and designs.
In Section 4, we establish the nonexistence of tight
$(r,s)$-designs for certain parameters.
In Section 5, we investigate the relationship between tight
$(2,2)$-designs and group divisible designs.
Finally, in Section 6, we characterize antipodal tight ternary
$(2,2)$-designs in terms of balanced weighing matrices,
establish sufficient conditions for antipodality,
and construct an infinite family of non-antipodal tight ternary $(2,2)$-designs.

\section{Nonbinary Johnson schemes and the bivariate polynomials}\label{sec:2}
Let $F=\{0,1,\ldots,q-1\}$.
For $u\in F^n$, the (Hamming) \emph{weight} $w_H(u)$ is the number of
nonzero coordinates in $u$.
Let $W_w(n,q)$ denote the subset of $F^n$ consisting of all vectors of
weight $w$. We write $X=W_w(n,q)$. 
For $u=(u_1,\ldots,u_n)$ and $v=(v_1,\ldots,v_n)$ in $F^n$, define
\[
e(u,v)=|\{\,i\mid u_i=v_i\ne0\,\}|
\quad\text{and}\quad
n(u,v)=|\{\,i\mid u_i\ne0,\;v_i\ne0\,\}|.
\]
Put $m=\min\{w,n-w\}$.
For integers $i,j$ satisfying
$0\leq j\leq i\leq w$ and $j\leq m$, define
\[
R_{i,j}
=
\{\,(u,v)\in X\times X
\mid e(u,v)=w-i,\ n(u,v)=w-j\,\}.
\]
Then, the pair
$
J_q(w,n)=\bigl(X,\{R_{i,j}\}\bigr)
$ 
forms a symmetric association scheme, which is called the
\emph{nonbinary Johnson scheme} for $q\geq3$. 

For $u,v\in X$, define their distance pair by
\[
d(u,v)=(x,y):=
\bigl(n(u,v)-e(u,v),\,w-n(u,v)\bigr).
\]
Here, $x$ is the number of coordinates at which both entries are
nonzero and distinct, while $y$ is the Johnson distance between
$\operatorname{supp}(u)$ and $\operatorname{supp}(v)$, where the support of $u$ is given by
\[
\operatorname{supp}(u)
=
\{\,i\in\{1,\ldots,n\}\mid u_i\ne0\,\}.
\]
For $(u,v)\in R_{i,j}$, the corresponding distance pair
$(x,y)=(n(u,v)-e(u,v),\,w-n(u,v))$ is given by $(x,y)=(i-j,j)$. 
The set of distance pairs occurring in $X$ is given by
\[
\mathcal D
=
\{(x,y)\in\mathbb Z_{\geq0}^2
\mid x+y\leq w,\ y\leq m\}.
\]

The nonbinary Johnson scheme has the bivariate $Q$-polynomial property \cite{BKZZ24,CVZZ24}.
In particular, if $0<w<n$, each primitive idempotent $E_{i,j}$ can be expressed as
a bivariate polynomial in $E_{1,0}$ and $E_{1,1}$ with respect to the Hadamard product.
The set of indices of $E_{i,j}$ is
\[
L
=
\left\{
(i,j)
\;\middle|\;
0\le j\le i\le w,\;
i-j\le m
\right\},
\qquad
m=\min\{w,n-w\}.
\]
For $(i,j)\in L$, let
\[
\Phi_{i,j}(x,y)
=
\frac{\binom{n}{j}}{\binom{w}{j}}
K_j^{(w-y,q-1)}(x)
Q_{i-j}^{(n-j,w-j)}(y),
\]
where
\[
K_s^{(n,q)}(x)
=
\sum_{\ell=0}^{s}
(-1)^\ell
(q-1)^{s-\ell}
\binom{n-x}{s-\ell}
\binom{x}{\ell},
\]
and
\[
Q_k^{(n,w)}(x)
=
\left(
\binom{n}{k}-\binom{n}{k-1}
\right)
\sum_{\ell=0}^{k}
(-1)^\ell
\frac{
\binom{k}{\ell}
\binom{n+1-k}{\ell}
}{
\binom{w}{\ell}
\binom{n-w}{\ell}
}
\binom{x}{\ell}.
\]
Our indexing differs from that of
Bannai--Kurihara--Zhao--Zhu \cite{BKZZ24}.
In the notation of \cite[Eq.~(3.10)]{BKZZ24}, we have
$Q_{ab}(xy)=\Phi_{a+b,a}(x,y)$. 
Note that $i$ is the total degree of $\Phi_{i,j}(x,y)$ and $j$ is the $x$-degree of $\Phi_{i,j}(x,y)$.

The polynomials $\Phi_{i,j}(x,y)$ form a system of orthogonal polynomials
with respect to the inner product
\[
\langle f(x,y), g(x,y) \rangle =\frac{1}{|X|}\sum_{(x,y) \in \mathcal{D}} k_{x,y} f(x,y) g(x,y), 
\]
where $k_{x,y}$ is the valency corresponding to the distance pair $(x,y)$.
By the valency formula in \cite{BKZZ24}, we have
\[
k_{x,y}
=
\binom{w}{y}
\binom{n-w}{y}
\binom{w-y}{x}
(q-2)^x(q-1)^y.
\]

For $(i,j)\in L$, the $(u,v)$-entry of the primitive idempotent $E_{i,j}$ can be expressed as 
\[
(E_{i,j})_{u,v}=\frac{1}{|X|}\Phi_{i,j}(d(u,v)). 
\]
  The multiplicity $m_{i,j}$  of $E_{i,j}$ is given by 
\[
m_{i,j}
=
\Phi_{i,j}(0,0)
=
(q-2)^j
\binom{n}{j}
\left(
\binom{n-j}{i-j}
-
\binom{n-j}{i-j-1}
\right).
\]
One has $\langle \Phi_{i,j}(x,y), \Phi_{s,t}(x,y)\rangle =\delta_{(i,j),(s,t)} m_{i,j}$.

For $0\leq s\leq r\leq m$, the polynomials
\[
\{\Phi_{i,j}(x,y)\mid 0\leq j\leq s,\ j\leq i\leq r\}
\]
form a basis of the space of polynomials of total degree at most $r$
and $x$-degree at most $s$.
Indeed, they are linearly independent by orthogonality,
and their number equals the number of monomials $x^j y^{i-j}$
with $0\leq j\leq s$ and $j\leq i\leq r$.

By the orthogonality relations, 
\[
\Phi_{i,j}(x,y)\Phi_{s,t}(x,y)
=
\sum_{(a,b)\in L}
q^{\,a,b}_{\,i,j;\,s,t}\Phi_{a,b}(x,y)
\]
as functions on $\mathcal D$, 
where
\begin{equation}\label{eq:const}
q^{\,0,0}_{\,i,j;\,s,t}
=
\delta_{(i,j),(s,t)}m_{i,j}.
\end{equation}
Hence the constant component of
$\Phi_{i,j}\Phi_{s,t}$ vanishes unless $(i,j)=(s,t)$.
Here $q^{\,a,b}_{\,i,j;\,s,t}$ are the Krein parameters
of the scheme and hence are nonnegative.

\section{Bivariate LP bound}\label{sec:3}
In this section, we derive upper bounds on the cardinalities of codes
and lower bounds on the cardinalities of designs using Delsarte's
linear programming method.
The bivariate $Q$-polynomial structure of the nonbinary Johnson scheme
allows us to express these bounds in polynomial form.
Throughout this section, expansions in the $\Phi$-basis
are understood as identities of functions on $\mathcal D$. 

We first recall the notion of a $T$-design.
For a nonempty subset $Y\subset X$, let $\phi_Y\in\mathbb{R}^X$
denote its characteristic vector, and define
\[
T(Y)=\{(i,j)\in L\setminus\{(0,0)\}\mid E_{i,j}\phi_Y=0\}.
\]
For $T\subset L\setminus\{(0,0)\}$, the set $Y$ is called
a \emph{$T$-design} if $T\subset T(Y)$.

For integers $0\le s\le r\le w$, put
\[
T_{r,s}
=\{(i,j)\in L\setminus\{(0,0)\}\mid i\le r,\ j\le s\}.
\]
For $r\le \min\{w,n-w\}$, $Y$ is an $(r,s)$-design if and only if it is
a $T_{r,s}$-design \cite{NWarXiv}.

We can determine the strength $T(Y)$ using the bivariate polynomials and the distance pair as follows. 
From the positive semidefiniteness of $E_{i,j}$, one has
\begin{equation} \label{eq:pd}
\sum_{u,v \in Y}\Phi_{i,j}(d(u,v))=|X|\sum_{u,v \in Y} (E_{i,j})_{u,v}\geq 0
\end{equation}
for any subset $Y\subset X$. 
\begin{lemma}\label{lem:equi}
    Let $Y$ be a nonempty subset of $X$. Then, the following are equivalent. 
\begin{enumerate}
    \item $Y$ is a $T$-design. 
    \item $\sum_{u,v \in Y} \Phi_{i,j}(d(u,v))=0$ for each $(i,j) \in T$. 
\end{enumerate}    
\end{lemma}
\begin{proof}
Let $\phi_Y$ be the characteristic vector of $Y$. 
    From the definition of $T$-designs, 
\begin{align*}
    \text{$Y$ is a $T$-design} &\iff \text{$E_{i,j}\phi_Y =0$ for each $(i,j) \in T$} \\
    & \iff \text{$\phi_Y^\top E_{i,j}\phi_Y=0$ for each $(i,j) \in T$}\\
    &\iff \text{$\sum_{u,v \in Y} \Phi_{i,j}(d(u,v))=0$ for each $(i,j) \in T$.} \qedhere
\end{align*}    
\end{proof}
\subsection{Bivariate LP bound for codes}
We recall the LP bound for codes in the nonbinary
Johnson scheme \cite[Theorem~1]{A90},
including its equality conditions.
\begin{theorem}
    Let $Y$ be a nonempty subset of $W_w(n,q)$. 
    If there exists a bivariate polynomial $P(x,y)=\sum_{(i,j) \in L}c_{i,j}\Phi_{i,j}(x,y)$ with $c_{i,j} \in \mathbb{R}$ such that 
    \begin{enumerate}
        \item $P(d(u,v))\leq 0$ for any distinct points $u,v \in Y$, and $P(0,0)>0$, 
        \item $c_{i,j}\geq 0$ for any $i,j$, and $c_{0,0}>0$,
    \end{enumerate}
    then 
    \[
    |Y| \leq \frac{P(0,0)}{c_{0,0}}. 
    \]
    Moreover, equality holds if and only if
$P(d(u,v))=0$ for all distinct $u,v\in Y$,
and $(i,j)\in T(Y)$ whenever $c_{i,j}>0$
and $(i,j)\ne(0,0)$.
\end{theorem}
\begin{proof}
    From the positive semidefiniteness in \eqref{eq:pd}, we have
\[
\begin{aligned}
c_{0,0}|Y|^2
&\leq \sum_{(i,j)\in L}c_{i,j}\sum_{u,v\in Y}\Phi_{i,j}(d(u,v))
= \sum_{u,v\in Y}\sum_{(i,j)\in L}c_{i,j}\Phi_{i,j}(d(u,v))\\
&= \sum_{u,v\in Y}P(d(u,v))
\leq P(0,0)|Y|.
\end{aligned}
\]
   Therefore, $|Y|\leq P(0,0)/c_{0,0}$.
Equality holds if and only if equality holds
in both inequalities above.
By Lemma~\ref{lem:equi}, these conditions are equivalent
to those stated in the theorem. 
\end{proof}
We show that Construction A combines codes attaining the LP bounds
in the Johnson and Hamming schemes to produce codes attaining
the bivariate LP bound.
\begin{constructionA}
Let $\mathcal B$ be a subset of $J(n,w)$, regarded as a family
of $w$-subsets of $\{1,\ldots,n\}$, and let
$C\subset H(w,q-1)$, where the alphabet of $H(w,q-1)$ is
$\overline{F}=F\setminus\{0\}$.
For each $B=\{i_1,\ldots,i_w\}\in\mathcal B$ with
$i_1<\cdots<i_w$ and each $c=(c_1,\ldots,c_w)\in C$,
define $y(B,c)\in W_w(n,q)$ by
\[
y(B,c)_i=
\begin{cases}
c_j & \text{if } i=i_j\ (1\leq j\leq w),\\
0 & \text{if } i\notin B.
\end{cases}
\]
Then we obtain a code
\[
Y=\{y(B,c)\mid B\in\mathcal B,\ c\in C\}
\subset J_q(w,n)
\]
of size $|\mathcal B||C|$.
\end{constructionA}

If $\mathcal B$ is an $r$-$(n,w,\lambda_1)$ design and
$C$ is an orthogonal array of strength $s$ and index $\lambda_2$
with no repeated rows, then the code $Y$ obtained by
Construction A is an $(r,s)$-$(n,w,q,\lambda_1\lambda_2)$-design
\cite{NWarXiv}. 

\begin{theorem}\label{thm:LP_product}
Let $\mathcal B\subset J(n,w)$ and
$C\subset H(w,q-1)$ be codes attaining their respective
LP bounds. Put $m=\min\{w,n-w\}$.
Let
\[
P(y)=\sum_{a=0}^m c_aQ_a^{(n,w)}(y),
\qquad
H(x)=\sum_{b=0}^w d_bK_b^{(w,q-1)}(x)
\]
be corresponding LP polynomials, where $c_a,d_b\geq0$.

Let $Y\subset J_q(w,n)$ be obtained from
$\mathcal B$ and $C$ by Construction A.
Then $Y$ attains the LP bound for $J_q(w,n)$
with the LP polynomial
\[
F(x,y)=P(y)\sum_{b=0}^w
d_bK_b^{(w-y,q-1)}(x).
\]
\end{theorem}

\begin{proof}
By the definitions of the bivariate polynomials,
\[
Q_a^{(n,w)}(y)=\Phi_{a,0}(x,y),
\qquad
K_b^{(w-y,q-1)}(x)
=\frac{\binom wb}{\binom nb}\Phi_{b,b}(x,y).
\]
Since the Krein parameters are nonnegative,
the product $\Phi_{a,0}\Phi_{b,b}$ has
nonnegative coefficients in the $\Phi$-basis.
Consequently, so does $F$.
Moreover, the constant coefficient of
$\Phi_{a,0}\Phi_{b,b}$ is zero unless $a=b=0$.
Thus the constant coefficient of $F$ is $c_0d_0>0$.

Since $\mathcal B$ and $C$ attain their LP bounds,
their LP polynomials vanish at every nonzero
distance occurring in the respective codes.
Hence, for distinct $u,v\in Y$, if their supports
are distinct, then $P(y)=0$, while if their
supports are equal, then $y=0$ and $H(x)=0$.
Therefore $F(d(u,v))=0$.

Since $F(0,0)=P(0)H(0)$, the LP bound gives
\[
|Y|
\leq \frac{F(0,0)}{c_0d_0}
=\frac{P(0)H(0)}{c_0d_0}
=|\mathcal B||C|
=|Y|.
\]
Thus $Y$ attains the LP bound.
\end{proof}
\begin{example}\label{ex:witt-hamming}
Let $\mathcal B$ be the Witt $4$-$(23,7,1)$ design,
and let $C$ be the orthogonal array of strength $3$
and index $2$ obtained from the binary $[7,4,3]$ Hamming code
by relabeling its symbols as $1$ and $2$.
Construction A gives a $(4,3)$-$(23,7,3,2)$-design $Y$
with $|Y|=253\cdot16=4048$.

The nonzero Johnson distances in $\mathcal B$ are $4,6$,
and the nonzero Hamming distances in $C$ are $3,4,7$.
Consider the LP polynomials
\begin{align*}
P(y)
&=(4-y)(6-y)
=\frac{24}{253}\sum_{a=0}^{2}Q_a^{(23,7)}(y),\\
H(x)
&=(3-x)(4-x)(7-x)\\
&=\frac14\left(
21K_0^{(7,2)}(x)+9K_1^{(7,2)}(x)
+7K_2^{(7,2)}(x)+3K_3^{(7,2)}(x)
\right).
\end{align*}
Theorem~\ref{thm:LP_product} gives the LP polynomial
\begin{align*}
F(x,y)
&=\frac{P(y)}4\left(
21+9K_1^{(7-y,2)}(x)
+7K_2^{(7-y,2)}(x)
+3K_3^{(7-y,2)}(x)
\right)\\
&=\frac{6}{4807}\Bigl[
399\sum_{i=0}^{2}\Phi_{i,0}
+171(\Phi_{1,1}+\Phi_{2,1})
+45\Phi_{3,1}\\
&\qquad
+133\Phi_{2,2}
+\frac{119}{2}\Phi_{3,2}
+\frac{70}{9}\Phi_{4,2}
+33\Phi_{3,3}
+8\Phi_{4,3}
+\frac{10}{17}\Phi_{5,3}
\Bigr],
\end{align*}
where the arguments $(x,y)$ of $\Phi_{i,j}$ are omitted.
Thus $Y$ attains the LP bound
\[
\frac{F(0,0)}{126/253}=4048.
\]

Moreover, by computing the distance distribution of $Y$
and applying Lemma~\ref{lem:equi}, we obtain
\[
T(Y)={}\{(i,0):1\le i\le4\}\cup\{(i,j):1\le j\le3,\ j\le i\le7\}\cup\{(i,j):5\le j\le7,\ j\le i\le7\}.
\]
\end{example}

\subsection{Bivariate LP bound for designs}
\begin{theorem} \label{thm:LP_design}
    Let $Y$ be a $T$-design in $J_q(w,n)$. 
    If there exists a bivariate polynomial $P(x,y)=\sum_{(i,j) \in L}c_{i,j}\Phi_{i,j}(x,y)$ with $c_{i,j} \in \mathbb{R}$ such that 
    \begin{enumerate}
        \item $P(x,y)\geq 0$ for any nonnegative integers $x,y$ such that $0\leq y\leq m=\min\{w,n-w\}$ and $0\leq x \leq w- y$, and $P(0,0)>0$, 
        \item $c_{i,j}\leq 0$ for any $(i,j) \not\in T\cup \{(0,0)\}$, and $c_{0,0}>0$,
    \end{enumerate}
    then 
    \[
    |Y| \geq \frac{P(0,0)}{c_{0,0}}. 
    \]
   Moreover, equality holds if and only if
$P(d(u,v))=0$ for all distinct $u,v\in Y$,
and $(i,j)\in T(Y)$ whenever $c_{i,j}<0$
and $(i,j)\notin T\cup\{(0,0)\}$. 
\end{theorem}
\begin{proof}
    From the positive semidefiniteness in \eqref{eq:pd} and Lemma \ref{lem:equi}, we have
\[
\begin{aligned}
c_{0,0}|Y|^2
&\geq \sum_{(i,j)\in L}c_{i,j}\sum_{u,v\in Y}\Phi_{i,j}(d(u,v))
= \sum_{u,v\in Y}\sum_{(i,j)\in L}c_{i,j}\Phi_{i,j}(d(u,v))\\
&= \sum_{u,v\in Y}P(d(u,v))
\geq P(0,0)|Y|.
\end{aligned}
\]
    Therefore, $|Y|\geq P(0,0)/c_{0,0}$.
Equality holds if and only if equality holds
in both inequalities above.
By Lemma~\ref{lem:equi}, these conditions are equivalent
to those stated in the theorem.
\end{proof}

Let $Y$ be a $(2e,2f)$-design with $0\le f\le e$ and $2e\le m$,
and put
\[
R(x,y)=\sum_{j=0}^{f}\sum_{i=j}^{e}\Phi_{i,j}(x,y).
\]
Then $P(x,y)=R(x,y)^2$ satisfies the assumptions of Theorem~\ref{thm:LP_design},
and its $\Phi_{0,0}$-coefficient is $R(0,0)$ by \eqref{eq:const}.
Thus we recover the Fisher-type lower bound
\[
|Y|\ge R(0,0)
=\binom{n}{e}\sum_{j=0}^{f}(q-2)^j\binom{e}{j}.
\]
Moreover, by the equality condition in
Theorem~\ref{thm:LP_design}, equality holds if and only if
\[
R(d(u,v))=0
\]
for all distinct $u,v\in Y$. 
For $f=0$, this lower bound coincides with the
classical Ray-Chaudhuri--Wilson bound for block designs
\cite[Theorem~1]{RCW75}. 

For odd $r\leq m$, we give alternative LP proofs
of the two lower bounds in
\cite[Corollary~5.3]{NWarXiv}. 
Let $\Phi'_{i,j}$ denote the polynomials of
$J_q(w-1,n-1)$, and put $X'=W_{w-1}(n-1,q)$.
Define
\[
R'(x,y)=\sum_{j=0}^{f}\sum_{i=j}^{e}\Phi'_{i,j}(x,y)
\]
and
\[
D'=R'(0,0)
=
\binom{n-1}{e}
\sum_{j=0}^{f}(q-2)^j\binom{e}{j}.
\]
Let $\mathcal D'$ denote the set of distance pairs occurring in $X'$,
and let $k'_{x,y}$ denote the corresponding valencies.
Then
\[
\mathcal D
=
\mathcal D'\cup
\{(w-j,j)\mid j=0,1,\ldots,m\},
\qquad m=\min\{w,n-w\}.
\]
We set $k'_{x,y}=0$ for $(x,y)\notin\mathcal D'$.

\begin{theorem}\label{thm:odd_r_even_s_LP}
Let $Y$ be a $(2e+1,2f)$-design in $J_q(w,n)$ with $2e+1\leq m$.  Then, 
\[
|Y|\geq\frac{n}{w}D'=
\frac{n}{w}\binom{n-1}{e}
\sum_{j=0}^{f}(q-2)^j\binom{e}{j}.
\]
If equality holds, then every distance pair $(x,y)$ between
distinct elements of $Y$ satisfies
\[
(w-x-y)R'(x,y)=0 \qquad\text{ and } \qquad
xR'(x-1,y)=0.
\]
\end{theorem}

\begin{proof}
We apply the bivariate LP lower bound with the auxiliary polynomial
\[
F(x,y)
=
(w-x-y)R'(x,y)^2+xR'(x-1,y)^2.
\]

First, we check the condition (1) in Theorem \ref{thm:LP_design}. 
Since
$x\geq0$ and $w-x-y\geq0$ hold, $F(x,y)$ is nonnegative for any distance pair $(x,y)$. 
It follows that $F(0,0)=w(D')^2>0$. 

We check the condition (2) in Theorem \ref{thm:LP_design}. 
The total degree of $F(x,y)$ is at most $2e+1$. We can rewrite
\[
F(x,y)
=
(w-y)R'(x,y)^2
+
x\left(R'(x-1,y)^2-R'(x,y)^2\right).
\]
Since $\deg_x R'\leq f$, we have
\[
\deg_x R'(x,y)^2\leq 2f.
\]
Moreover, the leading terms in $x$ cancel in
\[
R'(x-1,y)^2-R'(x,y)^2,
\]
so this difference has $x$-degree at most $2f-1$.
Therefore, the $x$-degree of $F(x,y)$ is at most $2f$. Thus, we can express
\[
F(x,y)
=
\sum_{j=0}^{2f}\sum_{i=j}^{2e+1}
c_{i,j}\Phi_{i,j}(x,y). 
\]
Thus $c_{i,j}=0$ for all
$(i,j)\in L\setminus(T_{2e+1,2f}\cup\{(0,0)\})$.  

We next compute the constant coefficient $c_{0,0}$.
The valency formulas give
\[
(w-x-y)k_{x,y}=wk'_{x,y},
\qquad
xk_{x,y}=w(q-2)k'_{x-1,y}.
\]
By the orthogonality relations in $X$, we have
\[
c_{0,0}
=
\langle 1,F\rangle
=
\frac{1}{|X|}
\sum_{(x,y)\in\mathcal D}k_{x,y}F(x,y).
\]
Using the valency formulas and the orthogonality relations in $X'$, we obtain 
\[
\begin{aligned}
\frac{1}{|X|}
\sum_{(x,y)\in\mathcal D}k_{x,y}F(x,y)
&= \frac{1}{|X|}
\sum_{(x,y)\in\mathcal D}k_{x,y}((w-x-y)R'(x,y)^2+xR'(x-1,y)^2)\\
&= \frac{1}{|X|}
\sum_{(x,y)\in\mathcal D}(wk'_{x,y}R'(x,y)^2+w(q-2)k'_{x-1,y}R'(x-1,y)^2)\\
&=
\frac{w(q-1)}{|X|}
\sum_{(x,y)\in\mathcal D'}
k'_{x,y}R'(x,y)^2\\
&=
\frac{w(q-1)|X'|}{|X|}D'
=
\frac{w^2}{n}D'>0,
\end{aligned}
\]
where
\[
\frac{|X'|}{|X|}
=
\frac{\binom{n-1}{w-1}(q-1)^{w-1}}
{\binom{n}{w}(q-1)^w}
=
\frac{w}{n(q-1)}.
\]

The LP lower bound now yields
\[
|Y|\geq\frac{F(0,0)}{c_{0,0}}=\frac{w(D')^2}{(w^2/n)D'}
=\frac{n}{w}D'.
\]

If equality holds, the equality condition in the LP argument gives
\[
F(d(u,v))=0
\qquad (u,v\in Y,\ u\neq v).
\]
Both summands defining $F$ are nonnegative on $\mathcal D$.
Hence $F(x,y)=0$ is equivalent to
\[
(w-x-y)R'(x,y)=0
\qquad \text{ and }\qquad
xR'(x-1,y)=0,
\]
as required.
\end{proof}

\begin{theorem}\label{thm:odd_r_odd_s_LP}
Let $Y$ be a $(2e+1,2f+1)$-design in $J_q(w,n)$ with $2e+1 \leq m$. Then,
\[
|Y|\geq (q-1)\frac{n}{w}D'
=
(q-1)\frac{n}{w}\binom{n-1}{e}
\sum_{j=0}^{f}(q-2)^j\binom{e}{j}.
\]
If equality holds, then every distance pair $(x,y)$ between
distinct elements of $Y$ satisfies
\[
(w-x-y)R'(x,y)=0.
\]
\end{theorem}
\begin{proof}
We follow the proof of Theorem~\ref{thm:odd_r_even_s_LP}, using
$F(x,y)=(w-x-y)R'(x,y)^2$.
The same argument shows that $F$ satisfies the assumptions
of Theorem~\ref{thm:LP_design}, with
\[
c_{0,0}
=\frac{w|X'|}{|X|}D'
=\frac{w^2}{n(q-1)}D',
\qquad
F(0,0)=w(D')^2.
\]
The asserted bound and equality condition follow.
\end{proof}

\begin{example}
Let $\mathcal B$ be a block $(2e+1)$-$(n,w,\lambda)$ design
with $2e+1\leq\min\{w,n-w\}$ and
\[
|\mathcal B|=\frac{n}{w}\binom{n-1}{e}.
\]
Applying Construction A to $\mathcal B$ and the orthogonal array
consisting of the $q-1$ constant words of length $w$, we obtain
a $(2e+1,1)$-design $Y$ with
\[
|Y|=(q-1)\frac{n}{w}\binom{n-1}{e}.
\]
Thus $Y$ attains the lower bound in Theorem~\ref{thm:odd_r_odd_s_LP}.
For instance, the Steiner systems $S(3,4,8)$, $S(3,6,22)$,
and $S(5,8,24)$ yield $(3,1)$-, $(3,1)$-, and $(5,1)$-designs
of sizes $14(q-1)$, $77(q-1)$, and $759(q-1)$, respectively.
\end{example}
We prove a new lower bound for $(2e,2f+1)$-designs with $2e \leq m$. 
For $0\leq f<e$, put
\[
P'(x,y)
=
\sum_{i=f}^{e-1}\Phi'_{i,f}(x,y).
\]
We also put
\[
D=R(0,0)
=
\binom{n}{e}\sum_{j=0}^{f}(q-2)^j\binom{e}{j}
\]
and
\[
B=(q-2)P'(0,0)
=
(q-2)^{f+1}
\binom{n-1}{e-1}\binom{e-1}{f}.
\]

\begin{lemma}\label{lem:derived_kernel_identity}
We have
\[
(q-2)(w-x-y)P'(x,y)-xP'(x-1,y)
=
\frac{w(f+1)}{n}
\sum_{i=f+1}^{e}\Phi_{i,f+1}(x,y).
\]
\end{lemma}

\begin{proof}
By the definition of $\Phi'_{i,f}$,
\[
\Phi'_{i,f}(x,y)
=
\frac{\binom{n-1}{f}}{\binom{w-1}{f}}
K_f^{(w-1-y,q-1)}(x)
Q_{i-f}^{(n-1-f,w-1-f)}(y).
\]
On the other hand,
\[
\Phi_{i+1,f+1}(x,y)
=
\frac{\binom{n}{f+1}}{\binom{w}{f+1}}
K_{f+1}^{(w-y,q-1)}(x)
Q_{i-f}^{(n-1-f,w-1-f)}(y).
\]

We use the following Krawtchouk identity, obtained by differentiating
the generating function in \cite[p.~151, Eq.~(54)]{MS77}
with respect to $z$ and comparing the coefficients of $z^f$:
\[
(q-2)(N-x)K_f^{(N-1,q-1)}(x)
-
xK_f^{(N-1,q-1)}(x-1)
=
(f+1)K_{f+1}^{(N,q-1)}(x).
\]
Putting $N=w-y$, we obtain
\[
(q-2)(w-x-y)\Phi'_{i,f}(x,y)
-x\Phi'_{i,f}(x-1,y)=(f+1)
\frac{\binom{n-1}{f}}{\binom{w-1}{f}}
K_{f+1}^{(w-y,q-1)}(x)
Q_{i-f}^{(n-1-f,w-1-f)}(y).
\]
Since
\[
\frac{\binom{n-1}{f}}{\binom{w-1}{f}}
=
\frac{w}{n}
\frac{\binom{n}{f+1}}{\binom{w}{f+1}},
\]
it follows that
\[
(q-2)(w-x-y)\Phi'_{i,f}(x,y)
-x\Phi'_{i,f}(x-1,y)
=
\frac{w(f+1)}{n}\Phi_{i+1,f+1}(x,y).
\]
Summing over $i=f,\ldots,e-1$ gives
\[
\begin{aligned}
(q-2)(w-x-y)P'(x,y)-xP'(x-1,y)
&=\frac{w(f+1)}{n}
\sum_{i=f}^{e-1}\Phi_{i+1,f+1}(x,y)\\
&=
\frac{w(f+1)}{n}
\sum_{i=f+1}^{e}\Phi_{i,f+1}(x,y),
\end{aligned}
\]
as required.
\end{proof}
\begin{theorem}\label{thm:even_r_odd_s_LP}
Let $Y$ be a $(2e,2f+1)$-design in $J_q(w,n)$ with $2e\leq m$. Then,
\[
|Y|
\geq
D+\frac{n}{w}B=\binom{n}{e}\sum_{j=0}^{f}(q-2)^j\binom{e}{j}
+
\frac{n}{w}(q-2)^{f+1}
\binom{n-1}{e-1}\binom{e-1}{f}.
\]
If equality holds, then every distance pair $(x,y)$ between
distinct elements of $Y$ satisfies
\[
yR(x,y)=0,\qquad
(w-x-y)
\left(
R(x,y)+\frac{n(q-2)}{w}P'(x,y)
\right)=0,
\]
and
\[
x
\left(
R(x,y)-\frac{n}{w}P'(x-1,y)
\right)=0.
\]
\end{theorem}

\begin{proof}
We apply the bivariate LP lower bound with the auxiliary polynomial
\[
\begin{aligned}
F(x,y)
=
\frac{1}{n}\Bigg\{
yR(x,y)^2
&+(w-x-y)
\left(
R(x,y)+\frac{n(q-2)}{w}P'(x,y)
\right)^2\\
&+x
\left(
R(x,y)-\frac{n}{w}P'(x-1,y)
\right)^2
\Bigg\}.
\end{aligned}
\]

First, we check condition (1) in Theorem \ref{thm:LP_design}.
For any distance pair $(x,y)$, $F(x,y)$ is nonnegative.
Moreover,
\[
F(0,0)
=
\frac{w}{n}
\left(
D+\frac{n}{w}B
\right)^2
>0.
\]

We next check condition (2) in Theorem \ref{thm:LP_design}.
Expanding $F(x,y)$ with Lemma \ref{lem:derived_kernel_identity}, we obtain
\[
\begin{aligned}
F(x,y)
=
\frac{w}{n}R(x,y)^2
&+
\frac{2(f+1)}{n}
R(x,y)
\sum_{i=f+1}^{e}\Phi_{i,f+1}(x,y)\\
&+
\frac{n}{w^2}
\left\{
(q-2)^2(w-x-y)P'(x,y)^2
+xP'(x-1,y)^2
\right\}.
\end{aligned}
\]
Since the total degree of $F(x,y)$
is at most $2e$ and the $x$-degree is at most $2f+1$, we can express
\[
F(x,y)
=
\sum_{j=0}^{2f+1}\sum_{i=j}^{2e}
c_{i,j}\Phi_{i,j}(x,y).
\]
Thus $c_{i,j}=0$ for all
$(i,j)\in L\setminus(T_{2e,2f+1}\cup\{(0,0)\})$. 

We next compute the constant coefficient $c_{0,0}$.
By the orthogonality relations in $X$,
\[
\frac{1}{|X|}
\sum_{(x,y)\in\mathcal D}
k_{x,y}R(x,y)^2
=
D.
\]
Also,
\[
\frac{1}{|X|}
\sum_{(x,y)\in\mathcal D}
k_{x,y}
R(x,y)
\sum_{i=f+1}^{e}\Phi_{i,f+1}(x,y)
=
0,
\]
since every term in $R$ has second index at most $f$.

For the last term, the valency formulas give
\[
(w-x-y)k_{x,y}=wk'_{x,y},
\qquad
xk_{x,y}=w(q-2)k'_{x-1,y}.
\]
Hence, using the orthogonality relations in $X'$ and replacing
$x-1$ by $x$ in the second sum, we obtain
\[
\begin{aligned}
&\frac{1}{|X|}
\sum_{(x,y)\in\mathcal D}
k_{x,y}
\left\{
(q-2)^2(w-x-y)P'(x,y)^2
+xP'(x-1,y)^2
\right\}\\
&\qquad=
\frac{w(q-2)(q-1)}{|X|}
\sum_{(x,y)\in\mathcal D'}
k'_{x,y}P'(x,y)^2\\
&\qquad=
\frac{w(q-2)(q-1)|X'|}{|X|}P'(0,0)\\
&\qquad=
\frac{w^2}{n}B,
\end{aligned}
\]
where
\[
\frac{|X'|}{|X|}
=
\frac{w}{n(q-1)}.
\]
Therefore,
\[
c_{0,0}
=
\frac{1}{|X|}
\sum_{(x,y)\in\mathcal D}
k_{x,y}F(x,y)=
\frac{w}{n}
\left(
D+\frac{n}{w}B
\right)>0.
\]

The LP lower bound now yields
\[
|Y|
\geq
\frac{F(0,0)}{c_{0,0}}
=
\frac{
\frac{w}{n}
\left(D+\frac{n}{w}B\right)^2
}{
\frac{w}{n}
\left(D+\frac{n}{w}B\right)
}=
D+\frac{n}{w}B.
\]

If equality holds, then the LP argument gives 
$
F(d(u,v))=0$ $(u,v\in Y,\ u\neq v)$, which implies the desired conditions. 
\end{proof}
\section{Nonexistence of tight $(r,s)$-designs}\label{sec:4}

\begin{theorem}\label{thm:nonexistence_large_n}
Fix $(r,s)=(2e,2f)$ with $e\geq 1$ and $0\leq f\leq e$.
For every $w\geq r$, there exists an integer $n_0\geq w+r-1$
such that, for every $q\geq 3$ and every $n>n_0$, no tight
$(r,s)$-$(n,w,q,\lambda)$-design exists.
\end{theorem}

\begin{proof}
Let $Y$ be a tight $(r,s)$-$(n,w,q,\lambda)$-design with
$(r,s)=(2e,2f)$. For sufficiently large $n$, we have
$
r\leq \min\{w,n-w\},
$
and hence the Fisher-type bound applies. By tightness,
\[
|Y|
=
\binom{n}{e}
\sum_{j=0}^{f}(q-2)^j\binom{e}{j}.
\]
On the other hand, by the combinatorial counting argument given in
\cite{NWarXiv}, we have
\[
|Y|
=
\lambda (q-1)^s
\frac{\binom{n}{r}}{\binom{w}{r}}.
\]
From these two expressions for $|Y|$, we obtain
\begin{equation} \label{eq:lambda}
    \lambda
=
\binom{w}{r}
\frac{\binom{n}{e}}{\binom{n}{2e}}
\frac{\displaystyle\sum_{j=0}^{f}(q-2)^j\binom{e}{j}}
{(q-1)^{2f}}.
\end{equation}
We show that the right-hand side is smaller than $1$ for sufficiently
large $n$.

First,
\[
\frac{\binom{n}{e}}{\binom{n}{2e}}
=
\frac{(2e)!}{e!}
\frac{1}
{(n-e)(n-e-1)\cdots(n-2e+1)}
\leq
\frac{(2e)!}{e!(n-r+1)^e}.
\]
Moreover, since $q\geq 3$ and $e\geq f$, we have
\[
\frac{\displaystyle\sum_{j=0}^{f}(q-2)^j\binom{e}{j}}
{(q-1)^{2f}}
\leq
\frac{(q-1)^f\displaystyle\sum_{j=0}^{f}\binom{e}{j}}
{(q-1)^{2f}}\leq
\frac{2^e}{(q-1)^f}\leq
2^{e-f}. 
\]
Consequently,
\[
\lambda
\leq
\frac{
2^{e-f}\binom{w}{r}(2e)!/e!
}{
(n-r+1)^e
}.
\]
The right-hand side is smaller than $1$ for sufficiently large $n$.
This contradicts the fact that $\lambda$ is a positive integer.
Hence no tight $(r,s)$-$(n,w,q,\lambda)$-design exists for all
sufficiently large $n$.
\end{proof}

\begin{remark}
The integer $n_0$ in Theorem~\ref{thm:nonexistence_large_n} can be
bounded explicitly in terms of $w,r,$ and $s$. Put
\[
C_{r,s,w}
=
\left(
2^{e-f}\binom{w}{r}\frac{r!}{e!}
\right)^{1/e}.
\]
Then, for example, we may take
\[
n_0
=
\max\left\{
w+r-1,\,
r-1+\left\lceil C_{r,s,w}\right\rceil
\right\}.
\]
\end{remark}
For fixed $w,r,$ and $s$, Theorem~\ref{thm:nonexistence_large_n}
reduces the existence problem for tight $(r,s)$-designs to finitely
many values of $n$. We use this together with the integrality of the
index, the integral zeros of the Fisher polynomial $R(x,y)$, and the linear
programming bound for codes.

\begin{theorem}\label{thm:nonexistence_small_w}
Suppose that $4\leq w\leq35$, $r$ and $s$ are even,
$4\leq r\leq w$, and $2\leq s\leq r$.
Then there is no tight $(r,s)$-design in $J_q(w,n)$
for any $q>2$ and $n\geq w+r$.
\end{theorem}

\begin{proof}
For $n>n_0$, the nonexistence follows from
Theorem~\ref{thm:nonexistence_large_n}.
Thus, it suffices to consider
\[
w+r\leq n\leq n_0,
\]
where $n_0$ is given in the preceding remark.

We next give an upper bound on $q$.
Since $\lambda$ is a positive integer, it follows from \eqref{eq:lambda} that
\[
1\leq \lambda
=\binom{w}{2e}\frac{\binom{n}{e}}{\binom{n}{2e}}
\frac{\sum_{j=0}^{f}\binom{e}{j}(q-2)^j}{(q-1)^{2f}}
\leq
\binom{w}{2e}\frac{\binom{n}{e}}{\binom{n}{2e}}
\frac{2^e}{(q-1)^f},
\]
where $e=r/2$ and $f=s/2$.
Hence
\[
q\leq 1+\left\lfloor
\left(
2^e\binom{w}{2e}
\frac{\binom{n}{e}}{\binom{n}{2e}}
\right)^{1/f}
\right\rfloor.
\]
Thus, it suffices to check finitely many parameter sets $(n,w,q,r,s)$.

For each such parameter set, we first check whether the index $\lambda$
given in \eqref{eq:lambda} is a positive integer.
For those satisfying this necessary condition, we
determine the admissible integral zeros of the Fisher polynomial
\[
R(x,y)
=
\sum_{j=0}^{s/2}\sum_{i=j}^{r/2}\Phi_{i,j}(x,y).
\]
If a tight $(r,s)$-design exists, every distance pair between
distinct points of the design must be one of these zeros.

Finally, using these possible distance pairs, we apply the linear
programming bound for codes to eliminate all remaining parameter
sets. In fact, all the remaining parameter sets with $w\leq 35$
are eliminated by LP polynomials involving only $\Phi_{i,j}$ with
$i\leq 4$. Hence no tight $(r,s)$-design exists.
\end{proof}

\section{Tight $(2,2)$-designs and group divisible designs}\label{sec:5}

In this section, we investigate the relationship
between $(2,2)$-designs and group divisible designs.
Throughout this section, we assume that
$q\geq 3$ and $1\leq\lambda<w<n$.

We recall the definition of group divisible designs
(see \cite[Section~IV.1]{CD2007}).
Let $\Omega$ be a finite set partitioned into $n$ groups
$G_1,G_2,\ldots,G_n$, each of which is a copy of $\overline{F}$.
A subset of $\Omega$ is said to be transverse
if it meets each group in at most one point.
A group divisible design (GDD) of type $(q-1)^n$ with block size $w$ and index $\lambda$
is an incidence structure $(\Omega,\mathcal{B})$, where the elements of $\Omega$ are called points
and $\mathcal{B}$ is a set of transverse $w$-subsets of $\Omega$, called blocks, such that every transverse
$2$-subset of $\Omega$ is contained in exactly $\lambda$ blocks.
A GDD is said to be square if
$|\mathcal{B}|=|\Omega| = n(q-1)$.
A square GDD is said to be symmetric
if its dual is again a GDD with the same parameters,
where 
the dual is obtained by interchanging the roles of points and blocks.

The Fisher-type bound in Section~3 gives
$|Y|\geq n(q-1)$ for a $(2,2)$-design $Y$
whenever $2\leq n-w$.
The following proposition shows that the same
bound holds for all $w<n$.

\begin{proposition}\label{prop:GDD}
For each $u\in X$, let $B_u$ be the transverse
$w$-subset of $\Omega$ consisting of the point of $G_i$
corresponding to $u_i$ for each $i\in\operatorname{supp}(u)$.
Then the map
\[
Y\longmapsto (\Omega,\{B_u\mid u\in Y\})
\]
gives a one-to-one correspondence between
$(2,2)$-$(n,w,q,\lambda)$-designs and
GDDs of type $(q-1)^n$ with block size $w$
and index $\lambda$.
Moreover, a $(2,2)$-$(n,w,q,\lambda)$-design $Y$ satisfies
\[
|Y|\geq n(q-1),
\]
with equality if and only if the corresponding GDD is square.
\end{proposition}
\begin{proof}
The map $u\mapsto B_u$ gives a one-to-one correspondence
between the elements of $X$ and the transverse
$w$-subsets of $\Omega$.
Under this correspondence, the defining condition
of a $(2,2)$-design is equivalent to the condition
that every transverse $2$-subset of $\Omega$ is
contained in exactly $\lambda$ blocks.

Put $\mathcal B=\{B_u\mid u\in Y\}$.
Since $w<n$, the corresponding GDD is regular,
and hence its point-block incidence matrix has
full row rank
(see \cite[Section~VI.42, 42.9]{CD2007}).
Thus,
\[
|Y|=|\mathcal B|\geq|\Omega|=n(q-1),
\]
with equality if and only if the GDD is square.
\end{proof}

In view of Proposition~\ref{prop:GDD}, we call
a $(2,2)$-$(n,w,q,\lambda)$-design $Y$ tight
if $|Y|=n(q-1)$.
By double counting, the parameters of a tight
$(2,2)$-$(n,w,q,\lambda)$-design satisfy
\begin{equation}\label{eq:tight-parameters}
(q-1)(n-1)\lambda=w(w-1).
\end{equation}
Moreover, by double counting, each nonzero symbol occurs exactly $w$ times in each coordinate of $Y$.

By Proposition~\ref{prop:GDD}, the known results
on square GDDs can be translated into the language
of tight $(2,2)$-designs.
Note that every square GDD considered in this section
is a regular symmetrical group divisible design
with $\lambda_1=0$ and $\lambda_2=\lambda$
in the terminology of \cite{Connor1952}.
We summarize below some of Connor's results
that will be used in the sequel.
Let $Y$ be a tight $(2,2)$-$(n,w,q,\lambda)$-design.
By \cite[Equation~(5.3)]{Connor1952}, we have
\begin{equation}\label{eq:intersection}
\bigl(w-(q-1)\lambda\bigr)e(u,v)
=\lambda\bigl(w-n(u,v)\bigr)
\end{equation}
for any distinct $u,v\in Y$.
Moreover, by \cite[Lemma~6.1]{Connor1952}, we have
\begin{equation}\label{eq:intersection-moment}
\sum_{v\in Y\setminus\{u\}}
e(u,v)(e(u,v)-\lambda)=0
\end{equation}
for each $u\in Y$.

We first characterize the symmetry of the GDD
corresponding to a tight $(2,2)$-design
in terms of $e(u,v)$.

\begin{proposition}\label{prop:symmetric-GDD}
Let $Y$ be a tight $(2,2)$-$(n,w,q,\lambda)$-design.
The corresponding GDD is symmetric if and only if 
$e(u,v)\in\{0,\lambda\}$ for any distinct $u,v\in Y$.
\end{proposition}

\begin{proof}
Since $|B_u\cap B_v|=e(u,v)$ for any $u,v\in Y$,
the assertion follows from
\cite[Theorem~2]{Jungnickel1980}.
\end{proof}
\begin{theorem}\label{thm:intersection-numbers}
Let $Y$ be a tight $(2,2)$-$(n,w,q,\lambda)$-design
and set $g=\gcd(w,\lambda)$.
If
\[
(g+1)(q-2)\lambda<w
\quad\text{or}\quad
w\leq\frac{(q-1)(g+1)}{g}\lambda,
\]
then $e(u,v)\in\{0,\lambda\}$ for any distinct $u,v\in Y$.
\end{theorem}

\begin{proof}
Let $u,v\in Y$ be distinct.
Since $w<n$, it follows from \eqref{eq:tight-parameters}
that $w>(q-1)\lambda$.
Moreover, since $\gcd(w-(q-1)\lambda,\lambda)=g$,
it follows from \eqref{eq:intersection} that
there exists a nonnegative integer $t$ such that
\[
e(u,v)=\frac{\lambda}{g}t,
\qquad
n(u,v)=w-\frac{w-(q-1)\lambda}{g}t.
\]
The inequalities $e(u,v)\leq n(u,v)$ and
$n(u,v)\geq 2w-n$ yield
\[
t\leq\frac{gw}{w-(q-2)\lambda}
\qquad\text{and}\qquad
t\leq\frac{g(n-w)}{w-(q-1)\lambda}
=\frac{g(w-1)}{(q-1)\lambda},
\]
respectively, where the last equality follows
from \eqref{eq:tight-parameters}.
Under either of the stated conditions, we have
\[
t\leq\min\left\{
\frac{gw}{w-(q-2)\lambda},
\frac{g(w-1)}{(q-1)\lambda}
\right\}<g+1.
\]
Since $t$ is an integer, we have $t\leq g$.
Consequently, $0\leq e(u,v)\leq\lambda$
for any distinct $u,v\in Y$.
Thus, every summand in \eqref{eq:intersection-moment}
is nonpositive, and hence
$e(u,v)\in\{0,\lambda\}$
for any distinct $u,v\in Y$.
\end{proof}

By Proposition~\ref{prop:symmetric-GDD},
the GDD corresponding to a tight $(2,2)$-design
satisfying the hypotheses of
Theorem~\ref{thm:intersection-numbers} is symmetric.
By \cite[Theorem~6.2]{Connor1952}, a square GDD
considered in this section is symmetric whenever
$\gcd(w,\lambda)=1$.
Since at least one of the two conditions in
Theorem~\ref{thm:intersection-numbers}
is always satisfied when $g=1$,
our theorem extends this result for the class
of GDDs considered here.

\section{Tight ternary $(2,2)$-designs and balanced weighing matrices}\label{sec:6}

In this section, we apply the results of the preceding
section to investigate the relationship between
tight ternary $(2,2)$-designs and balanced weighing matrices.
Throughout this section, we assume that $q=3$ and
$1\leq\lambda<w<n$, and take
$F=\{0,1,-1\}$ as the alphabet.
We regard a design as an array whose rows are its elements,
with the order of the rows being immaterial,
and write $|Y|$ for the cardinality of a design $Y$.

We recall the definitions of balanced weighing matrices
(see \cite[Section V.6]{CD2007}).
A weighing matrix of order $n$ and weight $w$
is an $n\times n$ matrix $W$ with entries in
$\{0,\pm1\}$ satisfying
\[
W W^\top=wI_n.
\]
A weighing matrix $W$ is said to be balanced
if its entrywise absolute value $|W|$ is the
incidence matrix of a symmetric $2$-$(n,w,\mu)$
design.
We denote by $BW(n,w,\mu)$ the set of all such
balanced weighing matrices.
Equivalently, an $n\times n$ matrix $W$ with entries
in $\{0,\pm1\}$ belongs to $BW(n,w,\mu)$ if and only if
\[
W W^\top=wI_n,
\qquad
|W||W|^\top=(w-\mu)I_n+\mu J_n,
\]
where $J_n$ denotes the all-ones matrix of order $n$.
These conditions are also equivalent to
\[
W^\top W=wI_n,
\qquad
|W|^\top|W|=(w-\mu)I_n+\mu J_n.
\]

\begin{definition}
An $(r,s)$-$(n,w,3,\lambda)$-design $Y$ is said to be
\emph{antipodal} if $-Y=Y$, where $-Y=\{-u\mid u\in Y\}$.
\end{definition}

The following proposition characterizes antipodal tight $(2,2)$-designs in terms of balanced weighing matrices.

\begin{proposition}\label{prop:BW}
Let $1\leq \lambda<w<n$ be integers.
The map
\[
W\longmapsto \begin{pmatrix}W\\-W\end{pmatrix}
\]
gives a one-to-one correspondence between
balanced weighing matrices $W\in BW(n,w,2\lambda)$,
up to row permutations and row sign changes,
and antipodal tight $(2,2)$-$(n,w,3,\lambda)$-designs.
\end{proposition}
\begin{proof}
Let $W\in BW(n,w,2\lambda)$, and set
\[
Y=\begin{pmatrix}W\\-W\end{pmatrix}.
\]
Since the rows of $W$ are mutually orthogonal and have weight $w>0$,
the $2n$ rows of $Y$ are distinct and have weight $w$.
Fix two distinct columns $i,j$ of $W$, and for
$\alpha,\beta\in\{1,-1\}$, define
\[
a_{\alpha,\beta}
=|\{r\mid W_{r,i}=\alpha,\ W_{r,j}=\beta\}|.
\]
Since the supports of any two distinct columns
of $W$ intersect in exactly $2\lambda$ positions,
we have
\[
a_{1,1}+a_{1,-1}+a_{-1,1}+a_{-1,-1}
=2\lambda.
\]
Moreover, by the orthogonality of the columns of $W$,
we have
\[
a_{1,1}-a_{1,-1}-a_{-1,1}+a_{-1,-1}=0.
\]
It follows that
\[
a_{1,1}+a_{-1,-1}
=a_{1,-1}+a_{-1,1}
=\lambda.
\]
Thus, each of the four ordered pairs in
$\{1,-1\}^2$ occurs exactly $\lambda$ times
in any two distinct columns of $Y$.
Therefore, $Y$ is a $(2,2)$-$(n,w,3,\lambda)$-design.
By construction, $Y$ is antipodal, and since
$|Y|=2n$, it is tight.

Conversely, let $Y$ be an antipodal tight
$(2,2)$-$(n,w,3,\lambda)$-design.
Since $Y$ is antipodal and $|Y|=2n$, we may write
\[
Y=\begin{pmatrix}W\\-W\end{pmatrix}
\]
after a suitable ordering of its elements, where
$W$ is an $n\times n$ matrix.
Each row of $W$ has exactly $w$
nonzero entries.
Since $Y$ is a $(2,2)$-design, any two distinct
columns of $W$ have exactly $2\lambda$ common
nonzero positions and are orthogonal.
Moreover, each column of $Y$ has weight $2w$.
Thus each column of $W$ has weight $w$.
Hence $W^\top W=wI_n$ and
\[
|W|^\top |W|=(w-2\lambda)I_n+2\lambda J_n.
\]
Therefore, $W\in BW(n,w,2\lambda)$.

The choice and ordering of the representatives of the antipodal pairs
are the only ambiguities in recovering $W$ from $Y$.
Thus the two constructions are mutually inverse up to row permutations
and row sign changes of $W$.
\end{proof}

The antipodality assumption in
Proposition~\ref{prop:BW} cannot be omitted in general,
as the following example shows.

\begin{example}\label{ex:non-antipodal}
Let $\sigma$ denote the cyclic shift on
$\{0,\pm1\}^{13}$ defined by
\[
\sigma(u_1,u_2,\ldots,u_{13})
=(u_{13},u_1,\ldots,u_{12}).
\]
Set
\begin{align*}
a&=(1,1,-1,1,1,1,0,-1,0,-1,1,0,0),\\
b&=(1,-1,-1,-1,-1,0,1,-1,1,0,0,-1,0),
\end{align*}
and define
\[
Y=\{\sigma^k(a),\sigma^k(b)\mid 0\leq k<13\}.
\]
By direct computation, the $26$ vectors in $Y$ are distinct,
and each has weight $9$. For each pair of distinct columns,
each of the four ordered pairs in $\{1,-1\}^2$ occurs exactly
three times. Thus $Y$ is a $(2,2)$-$(13,9,3,3)$-design, and it is tight since $|Y|=26=2\cdot13$.
Furthermore, $Y\cap(-Y)=\emptyset$.
In particular, $Y$ is not antipodal and hence cannot
be obtained from a balanced weighing matrix by
the construction in Proposition~\ref{prop:BW}.
\end{example}

We now establish sufficient conditions for
a tight ternary $(2,2)$-design to be antipodal.
To this end, we first give the following
characterization of antipodality.

\begin{proposition}\label{prop:antipodal}
Let $Y$ be a tight ternary
$(2,2)$-$(n,w,3,\lambda)$-design.
Then $Y$ is antipodal if and only if
$e(u,v)\in\{0,\lambda\}$ for any distinct $u,v\in Y$.
\end{proposition}

\begin{proof}
Suppose first that $Y$ is antipodal.
Let $u,v\in Y$ with $v\neq\pm u$.
Since $n(u,v)=n(u,-v)$ and $w>2\lambda$,
it follows from \eqref{eq:intersection} that
$e(u,v)=e(u,-v)$.
Together with $e(u,v)+e(u,-v)=n(u,v)$,
this yields $n(u,v)=2e(u,v)$.
Substituting this into \eqref{eq:intersection},
we obtain $e(u,v)=\lambda$.
Since $e(u,-u)=0$, the desired assertion follows.

Conversely, suppose that $e(u,v)\in\{0,\lambda\}$
for any distinct $u,v\in Y$.
For each $u\in Y$, double counting yields
\[
\sum_{v\in Y\setminus\{u\}}e(u,v)
=w(w-1)=2(n-1)\lambda.
\]
Since $|Y|=2n$, there exists a unique
$v\in Y\setminus\{u\}$ such that $e(u,v)=0$.
By \eqref{eq:intersection}, we have $n(u,v)=w$,
which implies $v=-u$.
Thus, $Y$ is antipodal.
\end{proof}

Combining Theorem~\ref{thm:intersection-numbers}
with Proposition~\ref{prop:antipodal}, we obtain
the following sufficient conditions for antipodality.

\begin{corollary}\label{cor:antipodal}
Let $1\leq\lambda<w<n$ be integers and set
$g=\gcd(w,\lambda)$.
If
\[
(g+1)\lambda<w
\qquad\text{or}\qquad
w \le \frac{2(g+1)}{g}\lambda,
\]
then every tight $(2,2)$-$(n,w,3,\lambda)$-design
is antipodal.
\end{corollary}
\begin{corollary}\label{cor:small-gcd}
Let $1\leq\lambda<w<n$ be integers.
If $\gcd(w,\lambda)\leq 2$, then every tight
$(2,2)$-$(n,w,3,\lambda)$-design is antipodal.
\end{corollary}
\begin{proof}
Set $g=\gcd(w,\lambda)$.
Since $g\leq 2$, we have
\[
(g+1)\lambda\leq\frac{2(g+1)}{g}\lambda.
\]
Thus at least one of the two inequalities in
Corollary~\ref{cor:antipodal} holds.
The assertion follows from
Corollary~\ref{cor:antipodal}.
\end{proof}

\begin{corollary}
If either condition in Corollary~\ref{cor:antipodal} holds,
then the map in Proposition~\ref{prop:BW} gives a one-to-one correspondence
between balanced weighing matrices in $BW(n,w,2\lambda)$,
up to row permutations and row sign changes,
and tight $(2,2)$-$(n,w,3,\lambda)$-designs.
\end{corollary}
\begin{proof}
This follows immediately from
Proposition~\ref{prop:BW} and
Corollary~\ref{cor:antipodal}.
\end{proof}

We conclude this section by extending Example~\ref{ex:non-antipodal}
to an infinite family of non-antipodal tight ternary $(2,2)$-designs.

\begin{theorem}\label{thm:non-antipodal-family}
For every integer $d\geq3$, there exists a tight
$(2,2)$-$(n,w,3,\lambda)$-design $Y$ with
\[
n=\frac{3^d-1}{2},\qquad w=3^{d-1},\qquad \lambda=3^{d-2}
\]
such that $Y\cap(-Y)=\emptyset$.
In particular, $Y$ is non-antipodal.
\end{theorem}

\begin{proof}
In this proof, we identify the alphabet $F$ with the finite field $\mathbb{F}_3$.
We proceed by induction on $d$.
The case $d=3$ is given by Example~\ref{ex:non-antipodal}.
Suppose that such a design $Y$ exists for some $d\geq3$, and put $A=Y\cup\{0\}$.

We first show that $A$ is an orthogonal array of strength $2$ and index $\lambda$.
Each nonzero symbol occurs $w=3\lambda$ times in each column of $Y$.
By the defining property of a $(2,2)$-design, each ordered pair of nonzero symbols occurs $\lambda$ times in any two distinct columns.
Hence each ordered pair with exactly one zero occurs $w-2\lambda=\lambda$ times.
Since $|A|=2n+1=9\lambda$, the pair $(0,0)$ also occurs $\lambda$ times.
Thus $A$ is an $\mathrm{OA}(2n+1,n,3,2)$.

Next, consider the set
\[
A+A=\{a+a'\mid a,a'\in A\}.
\]
Since $n=(3^d-1)/2>2d$ for $d\geq3$, we have
\[
|A+A|\leq|A|^2=3^{2d}<3^n=|\mathbb{F}_3^n|.
\]
Hence we may choose $b\in\mathbb{F}_3^n\setminus(A+A)$.
Put
\[
A_0=A_1=A,\qquad A_{-1}=\{a-b \mid a \in A\}.
\]
Since translation corresponds to a permutation of the symbols in each column,
each $A_t$ is an $\mathrm{OA}(2n+1,n,3,2)$.
Applying \cite[Theorem~3.1]{HLS22} to the column vector $(0,1,-1)^\top$
and the three orthogonal arrays $A_0,A_1,A_{-1}$,
we obtain, up to column permutations and symbol relabelings,
the orthogonal array
\[
A'=\{(a,a+t\mathbf{1},a-t\mathbf{1},t)
\mid t\in\mathbb{F}_3,\ a\in A_t\},
\]
where $\mathbf{1}$ denotes the all-ones vector of length $n$.
Thus $A'$ is an $\mathrm{OA}(6n+3,3n+1,3,2)$ with index $3\lambda$.

We next show that every nonzero row of $A'$ has weight $3w$.
If $t=0$ and $a\neq 0$, then $a\in Y$, and hence
\[
w_H(a,a,a,0)=3w_H(a)=3w.
\]
If $t\neq0$, then $a_i,a_i+t,a_i-t$ exhaust the elements of $\mathbb{F}_3$ for each $i$.
Thus
\[
w_H(a,a+t\mathbf{1},a-t\mathbf{1},t)
=2n+1=3w.
\]
The rows of $A'$ are distinct, since their first $n$ entries and last entry determine them.
Moreover, $A'$ contains the zero vector since $0\in A_0$.
Put $Y'=A'\setminus\{0\}$.
Removing the zero vector does not affect the number of occurrences of any ordered pair of nonzero symbols.
Thus $Y'$ is a $(2,2)$-$(3n+1,3w,3,3\lambda)$-design.
It is tight since
\[
|Y'|=3(2n+1)-1=2(3n+1).
\]

Finally, we show that $Y'\cap(-Y')=\emptyset$.
Suppose that two rows
$(a,a+t\mathbf{1},a-t\mathbf{1},t)$ and $(a',a'+t'\mathbf{1},a'-t'\mathbf{1},t')$ of $Y'$ form an antipodal pair.
Then $a=-a'$ and $t=-t'$.
If $t=t'=0$, then $a,a'\in Y$,
contrary to the induction hypothesis
$Y\cap(-Y)=\emptyset$.
Otherwise, we may assume that $t=1$ and $t'=-1$.
Since $a\in A$ and $a'\in A-b$, we have $a'+b\in A$.
Hence
\[
b=a+(a'+b)\in A+A,
\]
contrary to the choice of $b$.
Thus $Y'\cap(-Y')=\emptyset$.
Since
\[
3n+1=\frac{3^{d+1}-1}{2},\qquad
3w=3^d,\qquad
3\lambda=3^{d-1},
\]
this completes the induction.
\end{proof}

\bigskip
\noindent\textbf{Acknowledgments.}
H. Nozaki was partially supported by JSPS KAKENHI Grant Numbers
JP22K03402, JP24K06688, and JP26K00617.
Y. Watanabe was partially supported by JSPS KAKENHI Grant Number
JP26K06726.

\section*{Declarations}

\noindent\textbf{Conflict of Interest.}
The authors declare that they have no conflict of interest.

\medskip

\noindent\textbf{Data Availability Statement.}
The data supporting the findings of this study are available
from the corresponding author upon reasonable request.

\medskip

\noindent\textbf{AI Use Declaration.}
The authors used models in the GPT-6 family (OpenAI) to assist
in mathematical exploration, proof development, computations,
and manuscript preparation.
The authors take full responsibility for the mathematical results
and the content of this paper.

\end{document}